\documentclass[11pt]{article}
\usepackage{enumerate}
\usepackage{amssymb,a4wide,latexsym,makeidx,epsfig,fleqn}
\usepackage{amsthm}
\usepackage{amsmath}
\usepackage{enumerate}
\usepackage{extarrows}
\usepackage{graphicx}
\usepackage{subfigure}
\usepackage{float}
\usepackage{hyperref}
\usepackage[justification=centering]{caption}
\newtheorem{theorem}{Theorem}[section]

\newtheorem{definition}[theorem]{Definition}
\newtheorem{lemma}[theorem]{Lemma}

\newtheorem{corollary}[theorem]{Corollary}

\begin{document}
\textwidth 150mm \textheight 225mm
\title{The signless Laplacian spectral radius of graphs and digraphs with given essential connectivity
	\thanks{Supported by the National Natural Science Foundation of China (Nos. 12001434 and 12271439).}}
\author{Lixiang Cai$^{a}$, Weige Xi$^{a}$\footnote{Corresponding author.}\\
	{\small $^{a}$ College of Science, Northwest A\&F University, Yangling, Shaanxi 712100, P.R. China}\\
	{\small E-mail: clx1206@nwafu.edu.cn; xiyanxwg@163.com}\\}
	
\date{}
\maketitle
\begin{center}
\begin{minipage}{120mm}
\vskip 0.3cm
\begin{center}
{\small {\bf Abstract}}
\end{center}
{\small  \ A graph (resp. digraph) is trivial if it consists of exactly one vertex. For a connected graph $G$ (resp. a strongly connected digraph $\overrightarrow{G}$), the essential vertex connectivity, denoted by $\kappa'(G)$ (resp. $\kappa'(\overrightarrow{G})$), is the minimum cardinality of a vertex set whose deletion disconnects $G$ (res. destroys the strong connectivity of $\overrightarrow{G}$) and leaves at least two nontrivial connected (resp. strongly connected) components. In this paper, we determine the graph attaining the maximum signless Laplacian spectral radius among all connected graphs of order $n$ with given minimum degree $\delta$ and essential vertex connectivity $\kappa'$. Furthermore, we characterize the strongly connected digraph attaining the maximum $A_{\alpha}$ spectral radius among all strongly connected digraphs of order $n$ with given essential vertex connectivity $\kappa'$. As a corollary, we obtain the strongly connected digraph with maximum signless Laplacian spectral radius under the same constraints.

}
\end{minipage}
\end{center}

\section{Introduction }

Let $G=(V(G),E(G))$ be a graph of order $n$, where $V(G)=\{v_1,v_2,\ldots,v_n\}$ is the vertex set and $E(G)$ is the edge set. A graph $G$ is connected if, for any two distinct vertices $v_i,v_j\in V(G)$, there exists a path connecting $v_i$ and $v_j$. A graph is called trivial if it consists of exactly one vertex; otherwise, it is called nontrivial. In this paper, all graphs under consideration are finite, simple and connected.

For a graph $G$ with vertex set $V(G)=\{v_1,v_2,\ldots,v_n\}$, let $N_G(v_i)$ denote the neighborhood of $v_i$, defined by $N_G(v_i)=\{v_j\in V(G):v_iv_j\in E(G)\}$ and let $N_G[v_i]=N_G(v_i)\cup\{v_i\}$. The degree of $v_i$ is $d_G(v_i)=|N_G(v_i)|$. The maximum and minimum degrees of $G$ are $\Delta(G)=\max\limits_{v_i\in V(G)}d_G(v_i)$ and $\delta(G)=\min\limits_{v_i\in V(G)}d_G(v_i)$, respectively. For $S\subseteq V(G)$, let $G[S]$ denote the subgraph of $G$ induced by $S$, where
$V(G[S])=S$ and $E(G[S])=\{v_iv_j\in E(G):v_i,v_j\in S\}$. For $e\in E(G)$, let $G-e$ denote the graph obtained from $G$ by deleting the edge $e$. For two graphs $G$ and $H$, their union $G\cup H$ is defined by $V(G\cup H)=V(G)\cup V(H)$ and $E(G\cup H)=E(G)\cup E(H)$. If $G$ and $H$ are vertex-disjoint, their join, denoted by $G\vee H$, is the graph satisfying $V(G\vee H)=V(G)\cup V(H)$ and $E(G\vee H)=E(G)\cup E(H)\cup\{v_iv_j:v_i\in V(G),v_j\in V(H)\}$.

For a graph $G$ with vertex set $V(G)=\{v_1,v_2,\ldots,v_n\}$, the adjacency matrix of $G$ is the $n\times n$ matrix $A(G)=(a_{ij})$,
 where $a_{ij}=1$ if $v_iv_j\in E(G)$ and $a_{ij}=0$ otherwise. The degree matrix of $G$ is $D(G)=\operatorname{diag}(d_G(v_1),d_G(v_2),\ldots,d_G(v_n))$. The signless Laplacian matrix of $G$ is $Q(G)=D(G)+A(G)$. The largest eigenvalue of $Q(G)$ is called the signless Laplacian spectral radius of $G$, denoted by $q(G)$. By the Perron-Frobenius theorem, for a connected graph $G$, there exists a unique positive unit
vector $X$ called the Perron vector, such that $Q(G)X=q(G)X$.

The vertex connectivity of a connected graph $G$, denoted by $\kappa(G)$, is defined as
\[
\kappa(G)=\min\{|S|: S\subseteq V(G),\ G-S\text{ is disconnected or trivial}\}.
\]
In particular, for the complete graph $K_n$, we have $\kappa(K_n)=n-1$. The essential vertex connectivity of $G$, denoted by $\kappa'(G)$, is defined by
\[
\kappa'(G)=\min\{|S|: S\subseteq V(G),\ G-S\text{ contains at least two nontrivial connected components}\}.
\]

Connectivity is a fundamental concept in graph theory, and the spectral conditions for the connectivity of graphs have been extensively investigated. In 2010, Ye et al. \cite{YeFanWang2010} determined the unique extremal graph with maximum spectral radius and signless Laplacian spectral radius among all graphs of order $n$ with given vertex connectivity, respectively. In 2015, Lu and Lin \cite{LL2015} characterized the unique graph with the maximum spectral radius among all graphs of order $n$ with vertex connectivity satisfying $\kappa(G)\leq k\leq \delta(G)$. In 2019, Wang \cite{WangWang2019} characterized the graphs with the maximum $A_{\alpha}$ spectral radius among all graphs of order $n$ with given vertex connectivity. In 2026, Zhang \cite{Zhang2026} characterized the graphs with the second largest signless Laplacian
spectral radius among all graphs of fixed order and given vertex or edge connectivity. In the same year, Zhao et al. \cite{Zhao2026} determined the unique
extremal graph with the maximum signless Laplacian spectral
radius among all graphs of order $n$ with fixed minimum
degree and vertex connectivity.

Essential connectivity may be regarded as an extension of connectivity, and spectral extremal problems involving essential connectivity have only recently received attention. In 2026, Ding et al. \cite{DingLiWangMeng2026} characterized the extremal graphs with maximum spectral radius among all graphs of order $n$ with fixed minimum
degree and essential connectivity. They also determined the digraphs attaining the maximum spectral radius among all strongly connected
digraphs with given essential connectivity. More recently, Zhang et al. \cite{ZhangLiDing2026} investigated the minimum distance spectral radius of connected graphs and strongly connected digraphs with given essential vertex connectivity, and characterized the corresponding extremal graphs and digraphs. In this paper, we study the signless Laplacian spectral extremal problem with respect to essential connectivity. We first determine the unique
extremal graph attaining the maximum signless Laplacian spectral radius among all graphs of order $n$ with given minimum degree and essential connectivity.

Next, we also consider the signless Laplacian spectral extremal problem for the essential connectivity of digraphs. Let $\overrightarrow{G}=(V(\overrightarrow{G}),E(\overrightarrow{G}))$ be a digraph of order $n$, where $V(\overrightarrow{G})=\{v_1,v_2,\ldots,v_n\}$ is the vertex set and $E(\overrightarrow{G})$ is the arc set of $\overrightarrow{G}$. Each arc of a digraph $\overrightarrow{G}$ is represented by an ordered pair $(v_i,v_j)$, where $v_i,v_j\in V(\overrightarrow{G})$ and $(v_i,v_j)$ denotes an arc from $v_i$ to $v_j$. A digraph is called simple if it contains neither loops nor multiple arcs. A digraph is called strongly connected if, for every ordered pair of distinct vertices $v_i,v_j\in V(\overrightarrow{G})$, there exists a directed path from $v_i$ to $v_j$. For any vertex $v_i\in V(\overrightarrow{G})$, let $N_{\overrightarrow{G}}^+(v_i)=\{v_j\in V(\overrightarrow{G}) : (v_i,v_j)\in E(\overrightarrow{G})\}$ and $N_{\overrightarrow{G}}^-(v_i)=\{v_j\in V(\overrightarrow{G}) : (v_j,v_i)\in E(\overrightarrow{G})\}$ denote the out-neighborhood and in-neighborhood of $v_i$, respectively. The outdegree and indegree of $v_i$ in $\overrightarrow{G}$ are defined by $d_{\overrightarrow{G}}^+(v_i)=|N_{\overrightarrow{G}}^+(v_i)|$ and $d_{\overrightarrow{G}}^-(v_i)=|N_{\overrightarrow{G}}^-(v_i)|$, respectively.

For a digraph $\overrightarrow{G}$ of order $n$, let $A(\overrightarrow{G})=(a_{ij})_{n\times n}$ denote its adjacency matrix, where $a_{ij}=1$ if $(v_i,v_j)\in E(\overrightarrow{G})$ and $a_{ij}=0$ otherwise. Let $D(\overrightarrow{G})$ denote its outdegree diagonal matrix, where $D(\overrightarrow{G})=\operatorname{diag}(d^+_{\overrightarrow{G}}(v_1),\ldots,d^+_{\overrightarrow{G}}(v_n))$. The signless Laplacian matrix of $\overrightarrow{G}$ is defined by $Q(\overrightarrow{G})=D(\overrightarrow{G})+A(\overrightarrow{G})$. The eigenvalue of $Q(\overrightarrow{G})$ with the largest modulus is called the signless Laplacian spectral radius of $\overrightarrow{G}$, denoted by $q(\overrightarrow{G})$.

For $\alpha\in[0,1)$, the $A_{\alpha}$-matrix of $\overrightarrow{G}$ is defined as $$A_{\alpha}(\overrightarrow{G})=\alpha D(\overrightarrow{G})+(1-\alpha)A(\overrightarrow{G}).$$
It is clear that
$$A_0(\overrightarrow{G})=A(\overrightarrow{G}),\ \ \ 2A_\frac{1}{2}(\overrightarrow{G})=Q(\overrightarrow{G}).$$
Therefore, the family $A_\alpha(\overrightarrow{G})$ extends both $A(\overrightarrow{G})$ and $Q(\overrightarrow{G})$. The eigenvalue of $A_\alpha(\overrightarrow{G})$ with the largest modulus is called the $A_\alpha$ spectral radius of $\overrightarrow{G}$, denoted by $\rho_{\alpha}(\overrightarrow{G})$.
For $\alpha\in[0,1)$, if $\overrightarrow{G}$ is strongly connected, then
$A_\alpha(\overrightarrow{G})$ is irreducible. By the Perron-Frobenius theorem,
$\rho_\alpha(\overrightarrow{G})$ is a simple eigenvalue of $A_\alpha(\overrightarrow{G})$, and there exists a unique positive unit
eigenvector $X$, called the Perron vector, such that
$A_\alpha(\overrightarrow{G})X=\rho_\alpha(\overrightarrow{G})X$.

Let $\overrightarrow{G}$ be a digraph and let $S\subseteq V(\overrightarrow{G})$ be a vertex subset. The subdigraph of $\overrightarrow{G}$ induced by $S$ is denoted by $\overrightarrow{G}[S]$. For $v\in V(\overrightarrow{G})$, the digraph $\overrightarrow{G}-v$ is obtained from $\overrightarrow{G}$ by deleting $v$ and all arcs incident with $v$. For an arc $e\notin E(\overrightarrow{G})$ whose endpoints belong to $V(\overrightarrow{G})$, $\overrightarrow{G}+e$ denotes the digraph obtained by adding $e$ to $\overrightarrow{G}$, whereas, for $e\in E(\overrightarrow{G})$, $\overrightarrow{G}-e$ denotes the digraph obtained by deleting $e$ from $\overrightarrow{G}$.

Let $\overrightarrow{G}_1$ and $\overrightarrow{G}_2$ be vertex-disjoint digraphs. Their union, denoted by $\overrightarrow{G}_1\cup\overrightarrow{G}_2$, is the digraph defined by
$V(\overrightarrow{G}_1\cup\overrightarrow{G}_2)=V(\overrightarrow{G}_1)\cup V(\overrightarrow{G}_2)$
and
$E(\overrightarrow{G}_1\cup\overrightarrow{G}_2)=E(\overrightarrow{G}_1)\cup E(\overrightarrow{G}_2)$.
The join of $\overrightarrow{G}_1$ and $\overrightarrow{G}_2$, denoted by $\overrightarrow{G}_1\vee\overrightarrow{G}_2$, is the digraph satisfying
$V(\overrightarrow{G}_1\vee\overrightarrow{G}_2)=V(\overrightarrow{G}_1)\cup V(\overrightarrow{G}_2)$
and
$E(\overrightarrow{G}_1\vee\overrightarrow{G}_2)=E(\overrightarrow{G}_1)\cup E(\overrightarrow{G}_2)\cup\{(v_i,v_j),(v_j,v_i):v_i\in V(\overrightarrow{G}_1),\,v_j\in V(\overrightarrow{G}_2)\}$.

For a strongly connected digraph $\overrightarrow{G}$, its vertex connectivity, denoted by $\kappa(\overrightarrow{G})$, is defined as
\[
\kappa(\overrightarrow{G})=\min\{|S|: S\subseteq V(\overrightarrow{G}),\ \overrightarrow{G}-S \text{ is not strongly connected or trivial}\}.
\]
The essential vertex connectivity of a strongly connected $\overrightarrow{G}$ is defined by
\[
\kappa'(\overrightarrow{G})
=\min\left\{|S|:\substack{S\subseteq V(\overrightarrow{G}),\\
	\overrightarrow{G}-S\text{ has at least two nontrivial strongly connected components}}\right\}.
\]

The spectral radius and signless Laplacian of digraphs with given parameters have been well investigated. In 2012, Lin et al. \cite{LinShuWuYu2012} investigated extremal problems involving the spectral radius under prescribed clique number, girth, and vertex connectivity. In 2013, Lin and Drury \cite{LD1} characterized the extremal digraphs with maximum spectral radius among all digraphs with given arc connectivity or diameter. In 2014, Hong and You \cite{HongYou2014} determined the unique digraph which achieves the minimum (or maximum) signless Laplacian spectral radius among all strongly connected digraphs with given parameter such as vertex connectivity, clique number and girth. In 2016, Drury and Lin \cite{DL} determined the extremal digraphs with minimum spectral radius among all digraphs with given dichromatic number. In 2017, Xi and Wang \cite{XiWa} characterized the digraph attaining the maximum signless Laplacian spectral radius among all strongly connected digraphs with given order and dichromatic number. In 2019, Xi et al. \cite{XSW} characterized the digraph which has the maximum signless Laplacian spectral radius among all strongly connected digraphs with given arc connectivity.

However, there is not much known about the $A_\alpha$ spectral radius of the digraphs. In 2019, Liu et al. \cite{LWCL} characterized the digraph attaining the maximum $A_\alpha$ spectral radius among all strongly connected digraphs with given order and dichromatic number. In 2022, Xi et al. \cite{XiSoWang2022} determined the digraphs that attain the maximum (or minimum) $A_\alpha$
spectral radius among all strongly connected digraphs with given parameters, such as girth, clique number, vertex connectivity and arc connectivity. Motivated by the results in \cite{XiSoWang2022}, we also study the problem
of maximizing the $A_\alpha$ spectral radius of digraphs with given essential connectivity. As a corollary, we obtain the strongly connected digraph with maximum signless Laplacian spectral radius among all strongly connected digraphs with given essential connectivity.

\section{Preliminaries }

In this section, we present the main lemmas required for the subsequent proofs.

\begin{lemma}(\cite{CS})\label{le2.1}
Let $G$ be a connected graph and $G'$ be a subgraph of $G$. Then $q(G')\leq q(G)$. Moreover, if $G'$ is proper, then $q(G')< q(G)$.
\end{lemma}

\begin{lemma}(\cite{TFZ})\label{le2.2}
Let $v_1$ and $v_2$ be two distinct vertices of a connected graph $G$ of order $n$, and let $X=(x_1,x_2,\ldots,x_n)^T$ be the Perron vector of $Q(G)$. If $N_G(v_2)\setminus\{v_1\}\subset N_G(v_1)\setminus\{v_2\}$, then $x_1>x_2$. If, in addition, $N_G(v_2)\subseteq N_G[v_1]$ and $N_G(v_1)\subseteq N_G[v_2]$, then $x_1=x_2$.
\end{lemma}

\begin{lemma}(\cite{HZ})\label{le2.3}
Let $G$ be a connected graph of order $n$. Suppose that $u,v\in V(G)$ and $v_1,v_2,\ldots,v_s\in N_G(v)\setminus N_G(u),$ where $1\leq s\leq d_G(v)$. Let $G^*$ be the graph obtained from $G$ by deleting the edges $v v_i$ and adding the edges $u v_i$ for $1\leq i\leq s$. If $x_u\geq x_v,$ then $q(G)\leq q(G^*)$.
\end{lemma}

\begin{definition}
Let $M$ be an $n\times n$ real matrix with the following block partition:
\[
M=
\begin{pmatrix}
	M_{11}&M_{12}&\cdots&M_{1t}\\
	M_{21}&M_{22}&\cdots&M_{2t}\\
	\vdots&\vdots&\ddots&\vdots\\
	M_{t1}&M_{t2}&\cdots&M_{tt}
\end{pmatrix},
\]
where each diagonal block $M_{ii}$ is an $a_i\times a_i$ matrix and
$n=a_1+a_2+\cdots+a_t$. The quotient matrix $B$ of the
matrix $M$ (with respect to the given partition) is the $t\times t$ matrix whose $(i,j)$-entry is the average row sum of the blocks $M_{ij}$ of $M$. Furthermore, if every block $M_{ij}$ has constant row sum, then $B$ is called the equitable quotient matrix of $M$.
\end{definition}

\begin{lemma}(\cite{YouYangSoXi2019})\label{le2.5}
Let $M$ be an $n\times n$ nonnegative and irreducible matrix that admits the block structure described above and $B$ be its equitable quotient matrix. Then the spectral radius of the equitable quotient matrix $B$ equals the spectral radius of $M$.
\end{lemma}

\begin{lemma}\label{le2.6}
Let $a\geq1$ and $n=\sum\limits_{i=1}^{t}n_i+a$. If $n_1 \geq n_2 \geq \cdots \geq n_t \geq b$ and $n_1<n-a-b(t-1)$, then \[q(K_a \vee (K_{n_1}\cup K_{n_2}\cup\cdots\cup K_{n_t}))<q(K_a\vee(K_{n-a-b(t-1)}\cup (t-1)K_b)).\]
\end{lemma}

\begin{proof}
	Let $N=n-a-b(t-1)$ and let $G=K_a\vee(K_{n_1}\cup K_{n_2}\cup\cdots\cup K_{n_t})$. Since $n=\sum\limits_{i=1}^{t}n_i+a$, we have $N=n_1+\sum\limits_{i=2}^{t}(n_i-b)$. As $n_1<N$, there exists some $j\geq2$ with $n_j>b$.
	
Choose a vertex $v\in V(K_{n_j})$ and transfer it from $K_{n_j}$ to $K_{n_1}$, we obtain a new graph $G^*=K_a\vee(K_{n_1+1}\cup K_{n_2}\cup\cdots\cup K_{n_j-1}\cup\cdots\cup K_{n_t})$. Let $X$ be the Perron vector of $Q(G)$. By Lemma \ref{le2.2}, write $x_v=x_a$ for every $v\in V(K_a)$ and $x_v=x_i$ for every $v\in V(K_{n_i})$, $1\leq i\leq t$.
	
From $Q(G)X=q(G)X$, we have $q(G)x_i=(a+2n_i-2)x_i+ax_a$. Taking $i=1$, we get $(q(G)-a-2n_1+2)x_1=ax_a>0$, hence $q(G)>a+2n_1-2$. Since $n_1\geq n_j$, we also have $q(G)-a-2n_j+2>0$ and $q(G)-a-2n_1+2\leq q(G)-a-2n_j+2$. Furthermore, from $(q(G)-a-2n_1+2)x_1=(q(G)-a-2n_j+2)x_j$, we obtain $x_1\geq x_j$.
	
The transition from $G$ to $G^*$ deletes the $n_j-1$ edges joining $v$ to the other vertices of $K_{n_j}$ and adds the $n_1$ edges joining $v$ to the vertices of $K_{n_1}$. Consequently, $$X^{T}\bigl(Q(G^*)-Q(G)\bigr)X=n_1(x_1+x_j)^2-4(n_j-1)x_j^2\geq4n_1x_j^2-4(n_j-1)x_j^2=4(n_1-n_j+1)x_j^2>0.$$
Therefore, $q(G^*)\geq X^{T}Q(G^*)X>X^{T}Q(G)X=q(G)$.
	
Repeating this operation, we eventually obtain $n_2=n_3=\cdots=n_t=b$, and the resulting graph is $K_a\vee\bigl(K_N\cup(t-1)K_b\bigr)$, then
$$q\left(K_a\vee(K_{n_1}\cup\cdots\cup K_{n_t})\right)<q\left(K_a\vee\left(K_{n-a-b(t-1)}\cup(t-1)K_b\right)\right).$$
\end{proof}

\begin{lemma}(\cite{HongYou2014})\label{le2.7}
	Let $\overrightarrow{G}$ be a digraph and $\overrightarrow{H}$ be a spanning subdigraph of $\overrightarrow{G}$. Then
	
	(i) $\rho_\alpha(\overrightarrow{G})\geq \rho_\alpha(\overrightarrow{H})$.
	
	(ii) If $\overrightarrow{G}$ is strongly connected, and $\overrightarrow{H}$ is a proper subdigraph of $\overrightarrow{G}$, then $\rho_\alpha(\overrightarrow{G})>\rho_\alpha(\overrightarrow{H})$.
\end{lemma}

\begin{lemma}(\cite{BaGu})\label{le2.8}
	Let $\overrightarrow{G}$ be a strongly connected digraph and $S\subseteq V(\overrightarrow{G})$ such that $\overrightarrow{G}-S$ is not strongly connected. Let $\overrightarrow{C}_1,\overrightarrow{C}_2,\dots,\overrightarrow{C}_t$ be the strongly connected components of $\overrightarrow{G}-S$. Then we can relabel these components such that for every $i\in\{1,2,\dots,t\}$ and every vertex $v\in V(\overrightarrow{C}_i)$, all in-neighbors of $v$ belong to $S\cup\bigcup_{j=1}^i V(\overrightarrow{C}_j)$.
\end{lemma}

\section{The maximum signless Laplacian spectral radius of graphs with given essential connectivity}

For positive integers $n$, $\kappa'$ and $\delta$, let $\mathcal{G}(n,\kappa',\delta)$ denote the family of all connected graphs of order $n$, essential vertex connectivity $\kappa'$ and minimum degree $\delta$. Define $H_n^{\kappa',\delta}$ as follows: if $\kappa'>\delta-1$, let $H_n^{\kappa',\delta}$ be the graph obtained from $K_1\cup\bigl(K_{\kappa'}\vee(K_2\cup K_{n-\kappa'-3})\bigr)$ by adding $\delta-1$ edges between $K_1$ and $\delta-1$ distinct vertices of $K_{\kappa'}$, and one edge between $K_1$ and $K_2$; if $\kappa'\leq\delta-1$, let $H_n^{\kappa',\delta}=K_{\kappa'}\vee\bigl(K_{n-\delta-1}\cup K_{\delta-\kappa'+1}\bigr)$. In this section, we characterize the graph $H_{n}^{\kappa',\delta}$ attaining the maximum signless Laplacian spectral radius among all graphs in $\mathcal{G}(n,\kappa',\delta)$. In the following, for $S\subseteq V(G)$, let $c(G-S)$ denote the number of connected components of $G-S$.

\begin{theorem}
	Let $G$ be a connected graph of order $n$ with essential connectivity $\kappa'$ and minimum degree $\delta$, where $n\geq \kappa'+4$, then
	$$q(G)\leq q(H_{n}^{\kappa',\delta}),$$
and equality holds if and only if $G \cong H_{n}^{\kappa',\delta}.$
\end{theorem}

\begin{proof}
Suppose that $G$ is a connected graph attaining the maximum signless Laplacian spectral radius among all graphs in $\mathcal{G}(n,\kappa',\delta)$. Then there exists a nonempty subset $S\subseteq V(G)$ with $|S|=\kappa'$ such that $G-S$ contains at least two nontrivial components. Put $c(G-S)=r$, and let $C_1,C_2,\ldots,C_r$ denote the connected components of $G-S$, at least two of which are nontrivial, set $|C_i|=n_i$ for $1\leq i\leq r$. In what follows, we distinguish two cases according to the the relation between $\kappa'$ and $\delta$, and prove the desired result separately.

{\bf Case 1.} $\kappa'>\delta-1.$
	
	Choose a vertex $w\in V(G)$ such that $d_G(w)=\delta$, and let $d_S(w)=l$. Firstly, we have the following claims.
	
\textbf{Claim 1.} $w\notin S$.

	Otherwise, suppose that $w\in S$.
	
	When $d_S(w)=\delta$, we have $N_G(w)\subseteq S$, and $\kappa'\geq \delta+1$. Set $S_1=S-\{w\}$. Then $|S_1|=\kappa'-1$, and $G-S_1$ has $r+1$ connected components, namely $\{w\},C_1,C_2,\ldots,C_r$. In particular, $G-S_1$ still contains at least two nontrivial connected components, which contradicts the fact that the essential connectivity of $G$ is $\kappa'$.
	
	When $d_S(w)=\delta-1$, the vertex $w$ has exactly one neighbor outside $S$. Suppose that $N_{G-S}(w)\subset C_1$. Set $S_2=S-\{w\}$, then $|S_2|=\kappa'-1$, and $G-S_2$ has $r$ connected components, namely $\{w\}\cup C_1,C_2,\ldots,C_r$, at least two of which are still nontrivial connected components, which again contradicts the fact that the essential connectivity of $G$ is $\kappa'$.
	
	In what follows, we suppose that $d_S(w)\leq \delta-2$. The vertex $w$ has $\delta-l$ neighbors outside $S$, distributed among $C_1,C_2,\ldots,C_r$. Since $w\in S$, it follows from the definition of $\kappa'(G)$ that $w$ must be adjacent to at least one vertex of every nontrivial connected component of $G-S$. Otherwise, by setting $S_3=S-\{w\}$, the graph $G-S_3$ would still contain at least two nontrivial connected components, which contradicts the fact that the essential connectivity of $G$ is $\kappa'$.
	Suppose that $w$ is adjacent to $b$ connected components of $G-S$, where $2\leq b\leq r$. Thus, $G-S$ has the components $C_1,C_2,\ldots,C_b,C_{b+1},\ldots,C_r$. By the maximality of $q(G)$, we have $G-w\cong K_{\kappa'-1}\vee(K_{n_1}\cup K_{n_2}\cup\cdots\cup K_{n_r})$.
	
	Let $N_S(w)=\{v_1,v_2,\ldots,v_l\}$ and $S\setminus N_S(w)=\{v_{l+1},\ldots,v_{\kappa'-1}\}$. Let $H_i=N_G(w)\cap V(K_{n_i})$, where $|H_i|=h_i$ for $1\leq i\leq r$, and $\sum_{i=1}^{r}h_i=\delta-l$. It follows that $H_i=\emptyset$ and $|H_i|=0$ for $b+1\leq i\leq r$.
	
	Let $X$ be the Perron vector of $Q(G)$ corresponding to $q(G)$, and $x(v)$ denote the entry of $X$ corresponding to the vertex $v\in V(G)$. By Lemma \ref{le2.2}, for $v\in H_i$, set $x(v)=x_i$, for $v\in V(K_{n_i})\setminus H_i$, set $x(v)=x_i'$, all entries of $X$ corresponding to vertices in $N_S(w)$ have the same value, denoted by $x_{v_1}$, and all entries of $X$ corresponding to vertices in $S\setminus N_S(w)$ have the same value, denoted by $x_{v_{l+1}}$, and for the vertex $w$, let $x(w)=x_w$. Without loss of generality, assume that $x_1=\max\{x_i:1\leq i\leq r\}$. Since $Q(G)X=q(G)X$, we have
	\begin{equation}
		q(G)x_w=\delta x_w+l x_{v_1}+\sum\limits_{i=1}^{r}h_i x_i ,
	\end{equation}
	
	\begin{equation}
		q(G)x_i=(n_i+\kappa'-1)x_i+(h_i-1)x_i+(n_i-h_i)x_i'+x_w+l x_{v_1}+(\kappa'-l-1)x_{v_{l+1}} ,
	\end{equation}
	
	\begin{equation}
		q(G)x_i'=(n_i+\kappa'-2)x_i'+h_i x_i+(n_i-h_i-1)x_i'+l x_{v_1}+(\kappa'-l-1)x_{v_{l+1}},
	\end{equation}
	
	\begin{equation}
		q(G)x_{v_{l+1}}=(n-2)x_{v_{l+1}}+l x_{v_1}+(\kappa'-l-2)x_{v_{l+1}}+\sum\limits_{i=1}^{r}h_i x_i+\sum\limits_{i=1}^{r}(n_i-h_i)x_i',
	\end{equation}
	(4)-(2), taking $i=1$, we have
	\small{$$\begin{aligned}
		q(G)(x_{v_{l+1}}-x_1)
		={}&(n-3)x_{v_{l+1}}-(n_1+\kappa'-2)x_1
		+\sum\limits_{i=2}^{r}h_i x_i
		+\sum\limits_{i=2}^{r}(n_i-h_i)x_i'
		-x_w
		\\
		={}&(n_1+\kappa'-2)(x_{v_{l+1}}-x_1)
		+\left(\sum\limits_{i=2}^{r}n_i-1\right)x_{v_{l+1}}
		+\sum\limits_{i=2}^{r}h_i x_i
		+\sum\limits_{i=2}^{r}(n_i-h_i)x_i'
		-x_w.
	\end{aligned}
		$$}
Furthermore, by (2), (3) and (4), we have
		$$
		\begin{aligned}
		&q(G)\left[
		\left(\sum\limits_{i=2}^{r}n_i-1\right)x_{v_{l+1}}
		+\sum\limits_{i=2}^{r}h_i x_i
		+\sum\limits_{i=2}^{r}(n_i-h_i)x_i'
		-x_w
		\right]
		\\
		={}&
		\left(\sum\limits_{i=2}^{r}n_i-1\right)
		\left[
		(n-2)x_{v_{l+1}}
		+l x_{v_1}
		+(\kappa'-l-2)x_{v_{l+1}}
		+\sum\limits_{i=1}^{r}h_i x_i
		+\sum\limits_{i=1}^{r}(n_i-h_i)x_i'
		\right]
		\\
		&+\sum\limits_{i=2}^{r}h_i
		\left[
		(n_i+\kappa'-1)x_i
		+(h_i-1)x_i
		+(n_i-h_i)x_i'
		+x_w
		+l x_{v_1}
		+(\kappa'-l-1)x_{v_{l+1}}
		\right]
		\\
		&+\sum\limits_{i=2}^{r}(n_i-h_i)
		\left[
		(n_i+\kappa'-2)x_i'
		+h_i x_i
		+(n_i-h_i-1)x_i'
		+l x_{v_1}
		+(\kappa'-l-1)x_{v_{l+1}}
		\right]
		\\
		&-\delta x_w-lx_{v_1}-\sum\limits_{i=1}^{r}h_i x_i .
	\end{aligned}
	$$
	Since $\sum\limits_{i=2}^{r}n_i-1\geq1$, and $N_G(w)\setminus\{v_{l+1}\}\subset N_G(v_{l+1})\setminus\{w\}$, we have $x_w<x_{v_{l+1}}$, and
	$$
	\begin{aligned}
		&\left(\sum\limits_{i=2}^{r}n_i-1\right)
		\left[
		(n-2)x_{v_{l+1}}
		+l x_{v_1}
		+\sum\limits_{i=1}^{r}h_i x_i
		\right]-\delta x_w
		-lx_{v_1}
		-\sum\limits_{i=1}^{r}h_i x_i
		\\
		&\geq (n-2)(x_{v_{l+1}}-x_w)>0 .
	\end{aligned}
	$$
	Hence,
	$$q(G)\left[\left(\sum_{i=1}^{r}n_i-1\right)x_{v_{l+1}}+\sum_{i=2}^{r}h_i x_i+\sum_{i=2}^{r}(n_i-h_i)x_i'-x_w\right]>0.$$
	Therefore,
	$$\begin{aligned}
		&q(G)\left[q(G)-(n_1+\kappa'-2)\right](x_{v_{l+1}}-x_1)\\
		={}&q(G)\left[\left(\sum_{i=1}^{r}n_i-1\right)x_{v_{l+1}}+\sum_{i=2}^{r}h_i x_i+\sum_{i=2}^{r}(n_i-h_i)x_i'-x_w\right]>0.
	\end{aligned}$$
	As $K_{n_1+\kappa'-1}$ is a proper subgraph of $G$, we have $q(G)>2(n_1+\kappa'-1)-2=2(n_1+\kappa'-2)$. Thus, $x_{v_{l+1}}>x_1$.
	
	Choose one vertex $u\in H_1$, and construct
	$G'=G-\{wu_i|u_i\in H_i\setminus\{u\}, 1\leq i\leq b\}+\{wv_i:l+1\leq i\leq \delta-1\}.$
	Since $x_{v_{l+1}}>x_1$, by Lemma \ref{le2.3}, we have $q(G')>q(G).$
	
	In the graph $G'$, choose one vertex $v\in V(C_i)\setminus \{u\}$. Construct
	$G''=G'+\{vz:z\in V(C_i)\setminus\{v\},\ 1\leq i\leq r\}.$
	Let $S'=(S\setminus\{w\})\cup\{v\}.$ Then $G''\in\mathcal{G}(n,\kappa',\delta).$
	However, by Lemma \ref{le2.1}, we have $q(G'')>q(G')>q(G)$, which contradicts the maximality of $q(G)$.
	
	Consequently, $w\notin S$.
	
	\textbf{Claim 2.} $l=\delta-1$.
	
	Otherwise, $l=\delta$ or $l\leq\delta-2$. Furthermore, by Claim 1, we have $w\notin S$, and so  $w\in C_i$ for some $1\leq i\leq r$. Without loss of generality, assume that $w\in C_1$.
	
	\textbf{Subcase 1.} $l=\delta$.
	
Since $l=\delta$, we have $N_G(w)\subseteq S$, and hence $C_1=\{w\}$ is a trivial component. Therefore, $G-S$ has $r$ connected components $\{w\},C_2,\ldots,C_r$. Without loss of generality, let $C_2$ and $C_3$ be two nontrivial connected components of $G-S$. By the maximality of $q(G)$, we have $G-w\cong K_{\kappa'}\vee(K_{n_2}\cup K_{n_3}\cup\ldots\cup K_{n_r})$. Furthermore, we can obtain $r=3$. Otherwise, by adding all possible edges between $K_{n_3}$ and $K_{n_i}$ $(4\leq i\leq r)$, we obtain a graph $G'\in \mathcal{G}(n,\kappa',\delta)$ with $q(G)<q(G')$, which is a contradiction to the maximality of $q(G)$.
	
	Thus, $G-S$ has three connected components $C_1=\{w\},C_2,C_3$, and $G-w\cong K_{\kappa'}\vee(K_{n_2}\cup K_{n_3})$, where $n_2,n_3\geq2$. Hence, $G$ is obtained from $K_1\cup(K_{\kappa'}\vee(K_{n_2}\cup K_{n_3}))$ by adding $\delta$ disjoint edges between $K_1$ and $K_{\kappa'}$. Let $\widetilde{G}$ is obtained from $K_1\cup(K_{\kappa'}\vee(K_2\cup K_{n-\kappa'-3}))$ by adding $\delta$ disjoint edges between $K_1$ and $K_{\kappa'}$. By Lemma \ref{le2.6}, we have $q(G)\leq q(\widetilde{G})$, and equality holds if and only if $G\cong \widetilde{G}$. Since $q(G)$ is maximal, we obtain $G\cong \widetilde{G}$.
	
	Let $N_S(w)=\{v_1,v_2,\ldots,v_{\delta}\}$, $S\setminus N_S(w)=\{v_{\delta+1},v_{\delta+2},\ldots,v_{\kappa'}\}$, and $V(K_2)=\{u_1,u_2\}$. Let $E^+=\{u_2v|v\in K_{n-\kappa'-3}\}+\{wu_1\}$ and $E^-=\{wv_{\delta}\}+\{u_1u_2\}$. Construct $G_1=G+E^+-E^-$, obviously $G_1\in \mathcal{G}(n,\kappa',\delta)$, and we next compare the values of $q(G)$ and $q(G_1)$.
	
	Let $m=n-\kappa'-3$. Partition $V(G)$ into $\{w\}$, $\{v_1,\ldots,v_{\delta}\}$, $\{v_{\delta+1},\ldots,v_{\kappa'}\}$, $\{u_1,u_2\}$ and $V(K_m)$. Then the corresponding quotient matrix is
	$$B=\begin{bmatrix}
		\delta & \delta & 0 & 0 & 0\\
		1 & \kappa'+m+\delta+1 & \kappa'-\delta & 2 & m\\
		0 & \delta & 2\kappa'+m-\delta & 2 & m\\
		0 & \delta & \kappa'-\delta & \kappa'+2 & 0\\
		0 & \delta & \kappa'-\delta & 0 & \kappa'+2m-2
	\end{bmatrix}.$$
	By calculating $\det(tI-B)=(t-\kappa'-m)P(t),$ where
	$$\begin{aligned}
		P(t)
		={}&t^4-(\delta+4\kappa'+3m+1)t^3\\
		&+(4\delta\kappa'+3\delta m-\delta+5\kappa'^2+7\kappa'm+\kappa'+2m^2+6m-4)t^2\\
		&+(-5\delta\kappa'^2-7\delta\kappa'm+3\delta\kappa'-2\delta m^2-4\delta m+2\delta
		-2\kappa'^3\\
		&\quad-4\kappa'^2m-2\kappa'm^2-4\kappa'm+6\kappa'-4m^2+4)t\\
		&+2\delta(\kappa'+m)(\kappa'^2+\kappa'm-\kappa'+2m-2).
	\end{aligned}$$
	
	Next, partition $V(G_1)$ into $\{w\}$, $\{v_1,\ldots,v_{\delta-1}\}$, $\{v_{\delta},\ldots,v_{\kappa'}\}$, $\{u_1\}$, and $\{u_2\}\cup V(K_m)$. Then the corresponding quotient matrix is
	$$B_1=
	\begin{bmatrix}
		\delta & \delta-1 & 0 & 1 & 0\\
		1 & \kappa'+m+\delta & \kappa'-\delta+1 & 1 & m+1\\
		0 & \delta-1 & 2\kappa'+m-\delta+1 & 1 & m+1\\
		1 & \delta-1 & \kappa'-\delta+1 & \kappa'+1 & 0\\
		0 & \delta-1 & \kappa'-\delta+1 & 0 & \kappa'+2m
	\end{bmatrix}.$$
	By calculating $\det(tI-B_1)=(t-\kappa'-m-1)P_1(t)$, where
	$$\begin{aligned}
		P_1(t)
		={}&t^4-(\delta+4\kappa'+3m+1)t^3\\
		&+(4\delta\kappa'+3\delta m-\delta+5\kappa'^2+7\kappa'm+\kappa'+2m^2+3m+1)t^2\\
		&+(-5\delta\kappa'^2-7\delta\kappa'm+3\delta\kappa'-2\delta m^2-\delta m-3\delta\\
		&\quad-2\kappa'^3-4\kappa'^2m-2\kappa'm^2-2\kappa'm-2m^2+m+3)t\\
		&+2(\kappa'+m)(\delta\kappa'^2+\delta\kappa'm-\delta\kappa'+\delta m+\delta-m-1).
	\end{aligned}$$
	
	From Lemma \ref{le2.5}, $q(G)=\lambda(B)$ and $q(G_1)=\lambda(B_1)$, where $\lambda(B)$ and $\lambda(B_1)$ is the spectral radius of the matrix $B$ and $B_1$, respectively. We next prove that $q(G_1)>q(G)$. For simplicity, denote $q=q(G)$ and $q_1=q(G_1)$.
	
	Since $G$ contains a proper subgraph $K_{\kappa'+m}$, we have $q>2(\kappa'+m-1)>\kappa'+m$, let $t_0=2(\kappa'+m-1)$. Hence, the largest root of $\det(tI-B)$ is the largest root of $P(t)=0$. Similarly, the largest root of $\det(tI-B_1)$ is the largest root of $P_1(t)=0$.
	
	Therefore, we compare $P_1(t)$ and $P(t)$. Let $F(t)=P_1(t)-P(t)$. Then
	$$\begin{aligned}
		F(t)
		={}&(5-3m)t^2+(3\delta m-5\delta+2\kappa'm-6\kappa'
		+2m^2+m-1)t\\
		&-2\delta\kappa'm+6\delta\kappa'-2\delta m^2+6\delta m
		-2\kappa'm-2\kappa'-2m^2-2m .
	\end{aligned}$$
	Since $m=n-\kappa'-3\geq2$, then $5-3m<0$, thus $F(t)$ is a quadratic function with a negative leading coefficient.
	
	Let $z=\kappa'-\delta\geq0$ and $s=m-2\geq0$, i.e., $\kappa'=\delta+z$ and $m=s+2$. Calculate the value of $F'(t)$ at $t_0=2(\kappa'+m-1)$, we have $F'(t_0)=-(7\delta s+5\delta+10zs+6z+10s^2+7s-5)$, except for the extreme boundary case $\delta=1$, $z=0$, and $s=0$, i.e., $\delta=1$, $\kappa'=1$, and $m=2$, we have $F'(t_0)<0$.
	
	Set $F(t_0)=-2H$, where $H=2\delta^2 s+2\delta^2+6\delta zs+6\delta z+6\delta s^2+5\delta s-3\delta+4z^2s+4z^2+8zs^2+8zs+4s^3+4s^2-3s-1.$ If $\delta\geq2$, then $2\delta^2-3\delta-1>0$, and $2\delta s^2+5\delta s-3s=s(2\delta^2+5\delta-3)\geq0$. Since all remaining terms are also nonnegative, we obtain $H>0$, and hence $F(t_0)<0$.
	If $\delta=1$, $(z,s)\neq(0,0)$, then $H>0$ and $F(t_0)<0$. Therefore, except for the extreme boundary case $(\delta,\kappa',m)=(1,1,2)$, we have $F(t_0)<0$ and $F'(t_0)<0$. Since $F(t)$ is a quadratic function with a negative leading coefficient, it continues to decrease for $t>t_0$. Since $q>t_0$, we have $F(q)<0$, i.e., $P_1(q)-P(q)<0$. Since $P(q)=0$, it follows that $P_1(q)<0$.
	
	For the boundary case $(\delta,\kappa',m)=(1,1,2)$, we have
	$P(t)=(t-3)(t-2)(t^2-7t+4)$, and $q=\frac{7+\sqrt{33}}{2}>6$. Moreover, $F(t)=P_1(t)-P(t)=-(t-6)(t-2)$. Since $q>6$, we have $F(q)<0$, thus $P_1(q)<0$ also holds in the boundary case.
	
	Since $P_1(t)$ is a quartic polynomial with a positive leading coefficient, we have $P_1(t)\rightarrow+\infty$ as $t\rightarrow+\infty$. Together with $P_1(q)<0$, there exists $\theta>q$ such that $P_1(\theta)=0$. Since $\det(tI-B_1)=(t-\kappa'-m-1)P_1(t)$, $\theta$ is an eigenvalue of $B_1$. Because $q_1=\lambda(B_1)\geq\theta>q$, we obtain $q(G_1)>q(G)$, which contradicts the maximality of $q(G)$.
	Therefore, $l\neq\delta$.
	
	\textbf{Subcase 2.} $l\leq\delta-2$.
	
When $l\leq\delta-2$, we have $d_{G-S}(w)\geq2$, hence $|C_1|\geq2$. Assume $G-S$ has $r$ connected components $C_1,C_2,\ldots,C_r$, where $C_1$ is a nontrivial connected component. By the maximality of $q(G)$, we have $G-w\cong K_{\kappa'}\vee(K_{n_1-1}\cup K_{n_2}\cup\dots\cup K_{n_r})$. Furthermore, we can obtain $r=2$ and $G-w\cong K_{\kappa'}\vee(K_{n_1-1}\cup K_{n_2})$. Otherwise, by adding all possible edges between $K_{n_2}$ and $K_{n_i}$ $(3\leq i\leq r)$, we obtain $G''\in \mathcal{G}(n,\kappa',\delta)$ with $q(G'')>q(G)$, which contradicts the maximality of $q(G)$.
	
	Let $N_S(w)=\{v_1,\ldots,v_l\}$, $S\setminus N_S(w)=\{v_{l+1},\ldots,v_{\kappa'}\}$, and $N_{C_1}(w)=\{u_1,\ldots,u_{\delta-l}\}$. Based on the above discussion, we have $G-w\cong K_{\kappa'}\vee(K_{n_1-1}\cup K_{n_2})$, $n_1,n_2\geq 2$. Let $X$ be the Perron vector of $Q(G)$, and $x(v)$ denote the entry of $X$ corresponding to the vertex $v\in V(G)$. By Lemma \ref{le2.2}, for $u_i\in N_{C_1}(w)$, set $x(u_i)=x_1$, for $u\in V(K_{n_1})\setminus N_{C_1}(w)$, set $x(u)=x_1'$, for $u\in V(K_{n_2})$, set $x(u)=x_2$, for $v_i\in N_S(w)$, set $x(v_i)=x_{v_1}$, for $v_i\in S\setminus N_S(w)$, set $x(v_i)=x_{v_{l+1}}$, and for the vertex $w$, let $x(w)=x_w$. Then, from $Q(G)X=q(G)X$, we have
	$$q(G)x_{v_{l+1}}=(n-2)x_{v_{l+1}}+l x_{v_1}+(\kappa'-l-1)x_{v_{l+1}}+(\delta-l)x_1+(n_1-1-(\delta-l))x_1'+n_2x_2,$$
	
	$$q(G)x_1=(n-n_2-1)x_1+lx_{v_1}+(\kappa'-l)x_{v_{l+1}}+x_w+(\delta-l-1)x_1+(n_1-1-(\delta-l))x_1'.$$
	Therefore,
	$$\begin{aligned}
		q(G)(x_{v_{l+1}}-x_1)
		={}&(n-3)x_{v_{l+1}}
		-(n-n_2-2)x_1+n_2x_2-x_w\\
		={}&(n-n_2-2)(x_{v_{l+1}}-x_1)
		+(n_2-1)x_{v_{l+1}}+n_2x_2-x_w,
	\end{aligned}$$
	$$[q(G)-(n-n_2-2)](x_{v_{l+1}}-x_1)=(n_2-1)x_{v_{l+1}}+n_2x_2-x_w.$$
	In the above equation, since $n-n_2-2=\kappa'+n_1-2$ and $K_{\kappa'+n_1-1}$ is a proper subgraph of $G$, we have $q(G)>2(\kappa'+n_1-1)-2=2(\kappa'+n_1-2)>n-n_2-2$.
	Moreover, since $n_2\geq2$ and $N_G(w)\setminus\{v_{l+1}\}\subseteq N_G(v_{l+1})\setminus\{w\}$, we have $x_{v_{l+1}}>x_w$. Therefore, $(n_2-1)x_{v_{l+1}}-x_w>0$, which implies that the right-hand side is positive. Hence, $x_{v_{l+1}}>x_1$.
	
	Construct $G_2=G-\{wu_i|2\leq i\leq\delta-l\}+\{wv_j|l+1\leq j\leq\delta-1\}$. Obviously, $G_2\in \mathcal{G}(n,\kappa',\delta)$. However, since $x_{v_{l+1}}>x_1$, we have $q(G_2)>q(G)$, which is a contradiction to the maximality of $q(G)$.
	
Combining the above two subcases, we have $l=\delta-1$, completing the proof of Claim 2.
	
Since $G-S$ has $r$ connected components $C_1,C_2,\dots,C_r$, and by Claim 1, we have $w\notin S$, and so  $w\in C_i$ for some $1\leq i\leq r$. Without loss of generality, still assume that $w\in C_1$. By Claim 2, $d_S(w)=\delta-1$ and $d_{C_1}(w)=1$. By the maximality of $q(G)$, we have $G-w\cong K_{\kappa'}\vee(K_{n_1-1}\cup K_{n_2}\cup\dots\cup K_{n_r})$. Furthermore, we can obtain $r=2$ and $G-w\cong K_{\kappa'}\vee(K_{n_1-1}\cup K_{n_2})$, $n_1,n_2\geq 2$. Otherwise, by adding all possible edges between $K_{n_2}$ and $K_{n_i}$ $(3\leq i\leq r)$, we obtain $G^*\in \mathcal{G}(n,\kappa',\delta)$ with $q(G^*)>q(G)$, which is a contradiction to the maximality of $q(G)$. Then $G-S$ has two nontrivial connected components $C_1$ and $C_2$, and $G-w\cong K_{\kappa'}\vee(K_{n_1-1}\cup K_{n_2})$.

Let $N_{C_1}(w)=\{u\}$. Then $N_{C_1}(u)\setminus\{w\}\neq\emptyset$. Let $N_S(w)=\{v_1,\ldots,v_{\delta-1}\}$, $S\setminus N_S(w)=\{v_{\delta},\ldots,v_{\kappa'}\}$, and $V(C_2)=\{u_1,u_2,\ldots,u_{n_2}\}$. Let $X$ be the Perron vector of $Q(G)$. By Lemma \ref{le2.2},
 $\begin{aligned}
		x_{v_i}
		&=
		\begin{cases}
			x_{v_1}, & 2\leq i\leq \delta-1\\
			x_{v_{\delta}}, & \delta+1\leq i\leq \kappa'
		\end{cases},
	\end{aligned}$
for $v\in V(C_1)\setminus\{w,u\}$, $x_v=x_1$, and for $v\in V(C_2)$, $x_v=x_2.$
	
	\textbf{Claim 3.} $n_1\leq n_2$.
	
	Suppose to the contrary that $n_1>n_2$. Since $n_1,n_2\geq2$, we have $n_1\geq3$.
	
	Let $F^+=\{u_{n_2}v|v\in V(C_1)\setminus\{w\}\}\cup\{wu_1\}$, and $F^-=\{u_{n_2}u_i|1\leq i\leq n_2-1\}\cup\{wu\}$. Construct $G_3=G+F^+-F^-$, obviously, $G_3\in \mathcal{G}(n,\kappa',\delta)$. Moreover
	$$\begin{aligned}
		X^{T}(Q(G_3)-Q(G))X
		={}&(x_2+x_u)^2+(n_1-2)(x_2+x_1)^2+(x_w+x_2)^2\\
		&-\left[(n_2-1)(2x_2)^2+(x_w+x_u)^2\right]\\
		={}&(n_1-2)(x_1+x_2)^2-4(n_2-1)x_2^2\\
		&+(x_u+x_2)^2+(x_w+x_2)^2-(x_w+x_u)^2.
	\end{aligned}$$
	Let $I_1=(n_1-2)(x_1+x_2)^2-4(n_2-1)x_2^2$, $I_2=(x_u+x_2)^2+(x_w+x_2)^2-(x_w+x_u)^2$.
	From $Q(G)X=q(G)X$, we have
	\begin{equation}
		q(G)x_1=(\kappa'+n_1-2)x_1+(\delta-1)x_{v_1}+(\kappa'-\delta+1)x_{v_\delta}+x_u+(n_1-3)x_1.
	\end{equation}
	
	\begin{equation}
		q(G)x_2=(\kappa'+n_2-1)x_2+(\delta-1)x_{v_1}+(\kappa'-\delta+1)x_{v_\delta}+(n_2-1)x_2 .
	\end{equation}
	
	\begin{equation}
		q(G)x_w=\delta x_w+(\delta-1)x_{v_1}+x_u .
	\end{equation}
	
	\begin{equation}
		q(G)x_u=(\kappa'+n_1-1)x_u+(\delta-1)x_{v_1}+(\kappa'-\delta+1)x_{v_\delta}+x_w+(n_1-2)x_1.
	\end{equation}
	
	\begin{equation}
		q(G)x_{v_\delta}=(\kappa'+n_1+n_2-2)x_{v_\delta}+(\delta-1)x_{v_1}+(\kappa'-\delta)x_{v_\delta}+x_u+(n_1-2)x_1+n_2x_2.
	\end{equation}
	
	We first prove that $x_1>x_2$, using (5)-(6),
	$$\begin{aligned}
		q(G)(x_1-x_2)
		&=(\kappa'+2n_1-5)x_1-(\kappa'+2n_2-2)x_2+x_u\\
		&=(\kappa'+2n_2-2)(x_1-x_2)+x_u+(2n_1-2n_2-3)x_1 .
	\end{aligned}$$
	Thus, $$[q(G)-(\kappa'+2n_2-2)](x_1-x_2)=x_u+(2n_1-2n_2-3)x_1.$$ Since $K_{\kappa'+n_2}$ is a proper subgraph of $G$, we have $q(G)>2(\kappa'+n_2-1)=2\kappa'+2n_2-2>\kappa'+2n_2-2$.
	Moreover, since $n_1>n_2$, we have $n_1\geq n_2+1$. Since $x_u>x_1$, the right-hand side of the equation is positive, thus $x_1>x_2$.
	
	Next, we prove that $x_{v_\delta}>x_u$, using (9)-(8),
	$$\begin{aligned}
		q(G)(x_{v_\delta}-x_u)
		={}&(\kappa'+n_1+n_2-3)x_{v_\delta}
		-(\kappa'+n_1-2)x_u+n_2x_2-x_w\\
		={}&(\kappa'+n_1+n_2-3)(x_{v_\delta}-x_u)
		+(n_2-1)x_u+n_2x_2-x_w.
	\end{aligned}$$
	Hence, $$[q(G)-(\kappa'+n_1+n_2-3)](x_{v_\delta}-x_u)=(n_2-1)x_u+n_2x_2-x_w.$$ Since $q(G)>2(\kappa'+n_1-2)$, we have $q(G)-(\kappa'+n_1+n_2-3)>2(\kappa'+n_1-2)-(\kappa'+n_1+n_2-3)=\kappa'+n_1-n_2-1>0$ because $n_1\geq n_2+1$.
	Moreover, as $n_2\geq2$ and $N_G(w)\setminus\{u\}\subseteq N_G(u)\setminus\{w\}$, we have $x_u>x_w$. Therefore, the right-hand side of the equation is positive, hence $x_{v_\delta}>x_u$.
	
	Finally, we prove that $x_2>x_w$, using (6)-(7),

$$q(G)(x_2-x_w)=(\kappa'+2n_2-2)x_2+(\kappa'-\delta+1)x_{v_\delta}-\delta x_w-x_u.$$
Then, $$[q(G)-\delta](x_2-x_w)=(\kappa'+2n_2-\delta-2)x_2+(\kappa'-\delta+1)x_{v_\delta}-x_u.$$
	Since $q(G)>\delta$, $n_2\geq2$, $\kappa'\geq\delta$ and $x_{v_\delta}>x_u$, we have $x_2>x_w$.

Furthermore, as $n_1>n_2$, $x_1>x_2$ and $x_2>x_w$, we obtain
	$$\begin{aligned}
		I_1
		&=(n_1-2)(x_1+x_2)^2-4(n_2-1)x_2^2\\
		&>(n_2+1-2)\cdot4x_2^2-4(n_2-1)x_2^2=0.
	\end{aligned}$$
and
	$$\begin{aligned}
		I_2
		&=(x_u+x_2)^2+(x_w+x_2)^2-(x_w+x_u)^2\\
		&>(x_u+x_w)^2+(x_w+x_2)^2-(x_w+x_u)^2\\
		&>0 .
	\end{aligned}$$
	Therefore, $X^{T}(Q(G_3)-Q(G))X>0$, which implies $q(G_3)>q(G)$, a contradiction to the maximality of $q(G)$. Hence, $n_1\leq n_2$.
	
	\textbf{Claim 4.} $n_1=2$.
	
	Otherwise, $n_1\geq3$. Since $n_2\geq n_1$, we have $n_2\geq n_1\geq3$.
	
Firstly, one can easily obtain that $x_u>x_1$ and $x_u>x_w$. Next, we compare $x_2$ and $x_u$, using (6)-(8),
	$$
	\begin{aligned}
		q(G)(x_2-x_u)
		&=(\kappa'+2n_2-2)x_2-(\kappa'+n_1-1)x_u-(n_1-2)x_1-x_w\\
		&=(\kappa'+2n_2-2)(x_2-x_u)
		+(2n_2-n_1-1)x_u
		-(n_1-2)x_1-x_w.
	\end{aligned}
	$$
	Therefore,
	$$
	\begin{aligned}
		\left[q(G)-(\kappa'+2n_2-2)\right](x_2-x_u)
		&=(2n_2-n_1-1)x_u-(n_1-2)x_1-x_w\\
		&=2(n_2-n_1)x_u+(n_1-1)x_u-(n_1-2)x_1-x_w\\
		&=2(n_2-n_1)x_u+(n_1-2)(x_u-x_1)+(x_u-x_w).
	\end{aligned}
	$$
	Since $q(G)>2(\kappa'+n_2-1)>\kappa'+2n_2-2$, $n_2\geq n_1, x_u>x_1$ and $x_u>x_w$, we obtain $x_2>x_u$.
	
	Let $E_1^+=\{vu'|v\in N_{C_1}(u)\setminus\{w\},\ u'\in V(C_2)\}$, and $E_1^-=\{uv|v\in N_{C_1}(u)\setminus\{w\}\}$. Construct $G_4=G-E_1^-+E_1^+$, then $G_4\in \mathcal{G}(n,\kappa',\delta)$, and
	$$\begin{aligned}
		q(G_4)-q(G)
		&\geq X^{T}(Q(G_4)-Q(G))X\\
		&=n_2(n_1-2)(x_1+x_2)^2-(n_1-2)(x_1+x_u)^2\\
		&=(n_1-2)\left[n_2(x_1+x_2)^2-(x_1+x_u)^2\right].
	\end{aligned}$$
	Since $n_2\geq n_1\geq3$ and $x_2>x_u$, we have $q(G_4)-q(G)>0$, which implies $q(G_4)>q(G)$, a contradiction to the maximality of $q(G)$. Therefore, $n_1=2$, which completes the proof of Claim 4.
	
	By Claims 1-4, we have that $G$ is obtained from $K_1\cup\bigl(K_{\kappa'}\vee(K_2\cup K_{n-\kappa'-3})\bigr)$ by adding $\delta-1$ edges between $K_1$ and $\delta-1$ distinct vertices of $K_{\kappa'}$, and one edge between $K_1$ and $K_2$, i.e. $G\cong H_n^{\kappa',\delta}$ when $\kappa'>\delta-1$.
	
	\textbf{Case 2.} $\kappa'\leq\delta-1$.
	
	Suppose that $C_1$ is a nontrivial connected component, then we can directly obtain $r=2$. Otherwise, $r\geq3$. Adding all possible edges between $C_2$ and $C_i$ $(3\leq i\leq r)$, we obtain $G'$, where $G'\in \mathcal{G}(n,\kappa',\delta)$ and $q(G')>q(G)$, which is a contradiction to the maximality of $q(G)$. Therefore, $r=2$.
	
	Then $G-S$ have two connected components $C_1$ and $C_2$, which are all nontrivial, and let $|C_i|=n_i$, $n_i\geq 2$, $i\in\{1,2\}$. Then $q(G)\leq q\left(K_{\kappa'}\vee(K_{n_1}\cup K_{n_2})\right)$, with equality if and only if $G\cong K_{\kappa'}\vee(K_{n_1}\cup K_{n_2})$.
	
	Without loss of generality, suppose that $n_1\geq n_2$. Since the minimum degree of $G$ is $\delta$, we have $n_2\geq\delta-\kappa'+1$.
	
	By Lemma \ref{le2.6}, we obtain $q\left(K_{\kappa'}\vee(K_{n_1}\cup K_{n_2})\right)
	\leq
	q\left(K_{\kappa'}\vee(K_{n-\delta-1}\cup K_{\delta-\kappa'+1})\right)$, the equality holds if and only if $(n_1,n_2)=(n-\delta-1,\delta-\kappa'+1)$. Therefore, by the maximality of $q(G)$, we get $G\cong H_n^{\kappa',\delta}$.
	
Consequently, for a connected graph $G$ of order $n$ with essential connectivity $\kappa'$ and minimum degree $\delta$, where $n\geq \kappa'+4$, we have, in both two cases above,
	$$q(G)\leq q(H_{n}^{\kappa',\delta}),$$
with equality if and only if $G \cong H_{n}^{\kappa',\delta}.$

\end{proof}

\section{The maximum $A_\alpha$ spectral radius of digraphs with given essential connectivity}

Let $\overrightarrow{\mathcal{G}}(n,\kappa')$ denote the family of all strongly connected digraphs $\overrightarrow{G}$ of order $n$ and essential vertex connectivity $\kappa'$. Let $\overrightarrow{K}_n$ denote the complete digraph of order $n$, in which, for every pair of distinct vertices $v_i,v_j\in V(\overrightarrow{K}_n)$, both arcs $(v_i,v_j)$ and $(v_j,v_i)$ belong to $E(\overrightarrow{K}_n)$. Let $\overrightarrow{\Lambda}_{n,\kappa'}^{m}=\overrightarrow{K}_{\kappa'}\vee \left(\overrightarrow{K}_{m}\cup\overrightarrow{K}_{n-\kappa'-m}\right)\cup E,$
where $E=\{(u,v) \mid u\in V(\overrightarrow{K}_{m}),\ v\in V(\overrightarrow{K}_{n-\kappa'-m})\}.$ For $2\leq m\leq n-\kappa'-2$, we have $\overrightarrow{\Lambda}_{n,\kappa'}^{m}\in \overrightarrow{\mathcal{G}}(n,\kappa')$. In this section, we characterize the digraphs with the maximum $A_\alpha$-spectral radius among all graphs in $\overrightarrow{\mathcal{G}}(n,\kappa')$.

\begin{theorem}
	Let $\overrightarrow{G}$ be a strongly connected digraph of order $n$ with essential connectivity $\kappa'$, $n\geq \kappa'+4$. Then

$(i)$ for $\alpha=0$, $\rho_\alpha(\overrightarrow{G}) \leq\frac{n-2+\sqrt{(n-4)^2+8\kappa'}}{2}$,
and equality holds if and only if $\overrightarrow{G}\cong \overrightarrow{\Lambda}_{n,\kappa'}^{2}$ or $\overrightarrow{G}\cong \overrightarrow{\Lambda}_{n,\kappa'}^{n-\kappa'-2}$.

$(ii)$ for $0<\alpha<1$, $\rho_\alpha(\overrightarrow{G}) \leq \frac{n-2+\alpha(\kappa'+2)
+\sqrt{\left(n-\alpha(\kappa'+2)\right)^{2}-8(1-\alpha)(n-\kappa'-2)}}{2}$, and equality holds if and only if $\overrightarrow{G}\cong \overrightarrow{\Lambda}_{n,\kappa'}^{n-\kappa'-2}$.
\end{theorem}

\begin{proof}
	Suppose that $\overrightarrow{G}$ is the digraph with maximum $A_\alpha$ spectral radius in $\overrightarrow{\mathcal{G}}(n,\kappa')$. Then there exists a vertex subset $S\subseteq V(\overrightarrow{G})$ with $|S|=\kappa'$ such that $\overrightarrow{G}-S$ has at least two nontrivial strongly connected components. Let $\overrightarrow{C}_1, \overrightarrow{C}_2, \cdots,\overrightarrow{C}_r$ be $r$ strongly connected components of $\overrightarrow{G}-S$, where $r\geq 2$. Relabel these
	strongly connected components according to Lemma \ref{le2.8}. Let $\overrightarrow{C}_i$ be the first nontrivial strongly connected component in this ordering, where $1\leq i<r$.  Since
	$\overrightarrow{G}-S$ contains at least two nontrivial strongly connected
	components, there exists another nontrivial strongly connected component
	$\overrightarrow{C}_j$ with $i<j\leq r$. Then set $\overrightarrow{C}'_1
	=\overrightarrow{C}_1\cup\cdots\cup\overrightarrow{C}_i$ and $\overrightarrow{C}'_2=\overrightarrow{C}_{i+1}\cup\cdots\cup\overrightarrow{C}_r$, let $|V(\overrightarrow{C}'_1)|=m$ and $|V(\overrightarrow{C}'_2)|=n-\kappa'-m$. By the choice of the ordering above, for every $v\in V(\overrightarrow{C}'_1)$, $N^-_{\overrightarrow{G}}(v)\setminus V(\overrightarrow{C}'_1)\subseteq S$.
	Construct a new digraph $\overrightarrow{G'}$ from $\overrightarrow{G}$ by adding arcs such that the subdigraphs induced by $S\cup V(\overrightarrow{C}'_1)$ and $S\cup V(\overrightarrow{C}'_2)$ become complete digraphs, and adding all arcs $(u,v)$ with $u\in V(\overrightarrow{C}'_1)$ and $v\in V(\overrightarrow{C}'_2)$. Then $\overrightarrow{G}'\cong \overrightarrow{\Lambda}^{m}_{n,\kappa'}\in \overrightarrow{\mathcal{G}}(n,\kappa')$. Since $\overrightarrow{G}$ is a subdigraph of $\overrightarrow{G}'$, by Lemma \ref{le2.7}, $\rho_\alpha(\overrightarrow{G})\leq\rho_\alpha(\overrightarrow{G}')$ with equality if and only if  $\overrightarrow{G}\cong \overrightarrow{G'}$. Hence, by the maximality of $\rho_\alpha(\overrightarrow{G})$, we have $\overrightarrow{G}\cong \overrightarrow{\Lambda}^{m}_{n,\kappa'}$ for an integer $m\geq2$ and $n- k- m\geq2$.
	
	Now, partition the vertex set of $\overrightarrow{G}$ into $S$, $V(\overrightarrow{K}_{m})$ and $ V(\overrightarrow{K}_{n-\kappa'-m})$. Then the equitable quotient matrix of $A_{\alpha}(\overrightarrow{G})$ can be written as
	$$
	B(\overrightarrow{G})=
	\begin{pmatrix}
		\alpha n+(1-\alpha)\kappa'-1&(1-\alpha)m&(1-\alpha)(n-\kappa'-m)\\
		(1-\alpha)\kappa'&\alpha n+(1-\alpha)m-1&(1-\alpha)(n-\kappa'-m)\\
		(1-\alpha)\kappa'&0&n-(1-\alpha)\kappa'-m-1
	\end{pmatrix}.
	$$
	Consequently, by Lemma \ref{le2.5},
	$$
	\rho_{\alpha}(\overrightarrow{G})=\lambda(B(\overrightarrow{G}))
	=
	\frac12
	\left[
	-2+\alpha n-\alpha m+n
	+
	\sqrt{
		[(1-\alpha)n-(2-\alpha)m]^2
		+
		4(1-\alpha)\kappa'm
	}
	\right],
	$$
	where $\lambda(B(\overrightarrow{G}))$ is the spectral radius of the matrix $B(\overrightarrow{G})$.
	
	Let $h(m)=-2+\alpha n-\alpha m+n+\sqrt{L(m)},$ where $L(m)=[(1-\alpha)n-(2-\alpha)m]^2+4(1-\alpha)\kappa'm.$
	Then $h''(m)=\frac{4\kappa'(1-\alpha)^2[(2-\alpha)n-\kappa']}{L(m)^{3/2}}.$ Since $0\leq\alpha<1, \kappa'>0$ and $n-\kappa'\geq4,$ we have $(2-\alpha)n-\kappa'> n-\kappa'>0.$
	Thus, $h''(m)\geq0,$ the function $h(m)$ is convex on $[2,n-\kappa'-2]$. Hence, $\max\limits_{2\le m\le n-\kappa'-2} h(m)=\max\{h(2),h(n-\kappa'-2)\}.$ Thus, it remains to compare $h(2)$ and $h(n-\kappa'-2)$. Note that
	$$
	\begin{aligned}
		h(n-\kappa'-2)-h(2)&=-\alpha(n-\kappa'-4)+\sqrt{L(n-\kappa'-2)}-\sqrt{L(2)}\\
		&=-\alpha(n-\kappa'-4)
		+\frac{\alpha(n-\kappa'-4)[2n-\alpha(\kappa'+n)]}
		{\sqrt{L(n-\kappa'-2)}+\sqrt{L(2)}}\\
		&=\alpha(n-\kappa'-4)
		\left[
		\frac{2n-\alpha(\kappa'+n)}
		{\sqrt{L(n-\kappa'-2)}+\sqrt{L(2)}}-1
		\right],
	\end{aligned}
	$$
	where $$L(2)=\left[(1-\alpha)n-2(2-\alpha)\right]^2+8(1-\alpha)\kappa',$$
	$$L(n-\kappa'-2)=\left[(1-\alpha)n-(2-\alpha)(n-\kappa'-2)\right]^2+4\kappa'(1-\alpha)(n-\kappa'-2).$$
	If $\alpha(n-\kappa'-4)=0$, i.e., $\alpha=0$ or $n-\kappa'-4=0$, then $h(n-\kappa'-2)=h(2).$
	
Now assume that $\alpha(n-\kappa'-4)>0$. Then
	$$\operatorname{sgn}\bigl(h(n-\kappa'-2)-h(2)\bigr)=\operatorname{sgn}\left(\frac{2n-\alpha(\kappa'+n)}
	{\sqrt{L(n-\kappa'-2)}+\sqrt{L(2)}}-1\right),$$
	where $\operatorname{sgn}\bigl(h(n-\kappa'-2)-h(2)\bigr)$ denotes the sign of $h(n-\kappa'-2)-h(2)$.
	
	It remains to compare $2n-\alpha(\kappa'+n)$ with $\sqrt{L(n-\kappa'-2)}+\sqrt{L(2)}$. Next we prove that $2n-\alpha(\kappa'+n)>\sqrt{L(n-\kappa'-2)}+\sqrt{L(2)}$.
	First, we simplify the following expression,
	\[
	\begin{aligned}
		L(2)
		&=\bigl[(1-\alpha)n-2(2-\alpha)\bigr]^2
		+8(1-\alpha)\kappa'\\
		&=(1-\alpha)^2n^2
		-4(1-\alpha)(2-\alpha)n
		+4(2-\alpha)^2+8(1-\alpha)\kappa',
	\end{aligned}
	\]
	and
	\[
	\begin{aligned}
		L(n-\kappa'-2)
		&=\bigl[(1-\alpha)n-(2-\alpha)(n-\kappa'-2)\bigr]^2+4(1-\alpha)\kappa'(n-\kappa'-2)\\
		&=\bigl[(2-\alpha)(\kappa'+2)-n\bigr]^2+4(1-\alpha)\kappa'(n-\kappa'-2)\\
		&=n^2-2(2-\alpha)(\kappa'+2)n+(2-\alpha)^2(\kappa'+2)^2\\
		&\quad+4(1-\alpha)\kappa'n-4(1-\alpha)\kappa'(\kappa'+2).
	\end{aligned}
	\]
	Also,
	\[
	[2n-\alpha(\kappa'+n)]^2
	=(2-\alpha)^2n^2-2\alpha(2-\alpha)n\kappa'
	+\alpha^2\kappa'^2.
	\]
	Subsequently, we subtract $L(n-\kappa'-2)+L(2)$ from $[2n-\alpha(\kappa'+n)]^2$,
	\[
	\begin{aligned}
		&[2n-\alpha(\kappa'+n)]^2-L(n-\kappa'-2)-L(2)\\=&(2-\alpha)^2n^2-2\alpha(2-\alpha)n\kappa'+\alpha^2\kappa'^2\\
		&\quad-\Bigl[n^2-2(2-\alpha)(\kappa'+2)n+(2-\alpha)^2(\kappa'+2)^2+4(1-\alpha)\kappa'n-4(1-\alpha)\kappa'(\kappa'+2)\Bigr]\\
		&\quad-\Bigl[(1-\alpha)^2n^2-4(1-\alpha)(2-\alpha)n
		+4(2-\alpha)^2+8(1-\alpha)\kappa'\Bigr]\\
		=&2\Bigl\{(1-\alpha)^2\bigl[n\kappa'+2(n-\kappa'-2)\bigr]+(1-\alpha)\bigl[(n-\kappa')(n+4)-8\bigr]+2(n-\kappa'-2)\Bigr\}.
	\end{aligned}
	\]
	Since $0\leq\alpha<1$, $\kappa'>0$ and $n-\kappa'\geq4$, every term inside the braces is positive. Therefore,
	\[
	[2n-\alpha(\kappa'+n)]^2>L(n-\kappa'-2)+L(2).
	\]
	Next, we calculate
	\[
	\begin{aligned}
		&L(n-\kappa'-2)-L(2)\\
		=&\Bigl[(1-\alpha)n-(2-\alpha)(n-\kappa'-2)-\bigl((1-\alpha)n-2(2-\alpha)\bigr)\Bigr]\\
		&\quad\times\Bigl[(1-\alpha)n-(2-\alpha)(n-\kappa'-2)+\bigl((1-\alpha)n-2(2-\alpha)\bigr)\Bigr]\\
		&\quad+4(1-\alpha)\kappa'(n-\kappa'-2)-8(1-\alpha)\kappa'\\
		=&-(2-\alpha)(n-\kappa'-4)
		\bigl[2(1-\alpha)n-(2-\alpha)(n-\kappa')\bigr]+4(1-\alpha)\kappa'(n-\kappa'-4)\\
		=&(n-\kappa'-4)\Bigl\{-(2-\alpha)
		\bigl[2(1-\alpha)n-(2-\alpha)(n-\kappa')\bigr]+4(1-\alpha)\kappa'\Bigr\}\\
		=&\alpha(n-\kappa'-4)[2n-\alpha(\kappa'+n)].
	\end{aligned}
	\]
	Consequently,
	\[
	\begin{aligned}
		&\Bigl([2n-\alpha(\kappa'+n)]^2
		-L(n-\kappa'-2)-L(2)\Bigr)^2-4L(n-\kappa'-2)L(2)\\
		={}&[2n-\alpha(\kappa'+n)]^4
		-2[2n-\alpha(\kappa'+n)]^2
		\bigl[L(n-\kappa'-2)+L(2)\bigr]+\bigl[L(n-\kappa'-2)-L(2)\bigr]^2\\
		={}&[2n-\alpha(\kappa'+n)]^2
		\Bigl\{[2n-\alpha(\kappa'+n)]^2
		-2L(n-\kappa'-2)-2L(2)+\alpha^2(n-\kappa'-4)^2\Bigr\}.
	\end{aligned}
	\]
	Substituting the expanded expressions for $L(n-\kappa'-2)$ and $L(2)$ into the braces and collecting terms yields
	$$[2n-\alpha(\kappa'+n)]^2-2L(n-\kappa'-2)-2L(2)+\alpha^2(n-\kappa'-4)^2=32(1-\alpha)(n-\kappa'-2).$$
	Therefore,
	\small{$$\Bigl([2n-\alpha(\kappa'+n)]^2
		-L(n-\kappa'-2)-L(2)\Bigr)^2-4L(n-\kappa'-2)L(2)=32(1-\alpha)(n-\kappa'-2)[2n-\alpha(\kappa'+n)]^2>0.$$}
	Together with $[2n-\alpha(\kappa'+n)]^2-L(n-\kappa'-2)-L(2)>0$, this implies
	\[
	[2n-\alpha(\kappa'+n)]^2-L(n-\kappa'-2)-L(2)
	>2\sqrt{L(n-\kappa'-2)L(2)}.
	\]
	Hence,
	\[
	[2n-\alpha(\kappa'+n)]^2>
	\bigl(\sqrt{L(n-\kappa'-2)}+\sqrt{L(2)}\bigr)^2.
	\]
	Finally, since $2n-\alpha(\kappa'+n)>0$, we have $2n-\alpha(\kappa'+n)>\sqrt{L(n-\kappa'-2)}+\sqrt{L(2)}$, which implies $\frac{2n-\alpha(\kappa'+n)}{\sqrt{L(n-\kappa'-2)}+\sqrt{L(2)}}>1,$ and
	$$h(n-\kappa'-2)-h(2)=\alpha(n-\kappa'-4)\left[\frac{2n-\alpha(\kappa'+n)}{\sqrt{L(n-\kappa'-2)}+\sqrt{L(2)}}-1\right]>0.$$
	Hence, $h(n-\kappa'-2)> h(2)$.

Therefore, for $\alpha=0$, $h(n-\kappa'-2)=h(2)$, and the maximum value of $h(m)$ is attained at $m=2$ or $m=n-\kappa'-2$; for $0<\alpha<1$ and $n-\kappa'>4$, we have $h(n-\kappa'-2)>h(2)$, and the maximum value of $h(m)$ is attained at $m=n-\kappa'-2$; for $0<\alpha<1$ and $n-\kappa'=4$, we have $n-\kappa'-2=2=m$, the maximum value of $h(m)$ is also attained at $m=n-\kappa'-2$. Hence, for any strongly connected digraph $\overrightarrow{G}$ of order $n$ with essential connectivity $\kappa'$ and $n\geq \kappa'+4$,

$(i)$ for $\alpha=0$, $\rho_\alpha(\overrightarrow{G}) \leq\frac{n-2+\sqrt{(n-4)^2+8\kappa'}}{2}$,
 and equality holds if and only if $\overrightarrow{G}\cong \overrightarrow{\Lambda}_{n,\kappa'}^{2}$ or $\overrightarrow{G}\cong \overrightarrow{\Lambda}_{n,\kappa'}^{n-\kappa'-2}$.

$(ii)$ for $0<\alpha<1$, $\rho_\alpha(\overrightarrow{G}) \leq \frac{n-2+\alpha(\kappa'+2)
+\sqrt{\left(n-\alpha(\kappa'+2)\right)^{2}-8(1-\alpha)(n-\kappa'-2)}}{2}$, and equality holds if and only if $\overrightarrow{G}\cong \overrightarrow{\Lambda}_{n,\kappa'}^{n-\kappa'-2}$.
	
\end{proof}

Note that $A_0(\overrightarrow{G})=A(\overrightarrow{G})$, and $2A_\frac{1}{2}(\overrightarrow{G})=Q(\overrightarrow{G})$. From Theorem 4.1, we
can deduce the corresponding results on the spectral radius and the signless Laplacian spectral radius of digraphs.

\begin{corollary}(\cite{DingLiWangMeng2026})
	The digraphs $\overrightarrow{\Lambda}_{n,\kappa'}^{2}$ and $\overrightarrow{\Lambda}_{n,\kappa'}^{n-\kappa'-2}$ maximize the spectral radius among all digraphs in $\overrightarrow{\mathcal{G}}_{n,\kappa'}$.
\end{corollary}

\begin{corollary}
	Let $\overrightarrow{G}$ be a strongly connected digraph of order $n$ with essential connectivity $\kappa'$, $n\geq \kappa'+4$, then
	$$q(\overrightarrow{G}) \leq q(\overrightarrow{\Lambda}_{n,\kappa'}^{n-k'-2}),$$
and equality holds if and only if $\overrightarrow{G}\cong\overrightarrow{\Lambda}_{n,\kappa'}^{n-k'-2}$.
\end{corollary}



\end{document}